\documentclass[11pt]{amsart}
\usepackage[margin=1.2in]{geometry}
\usepackage{amssymb,booktabs}
\usepackage[colorlinks=true,linkcolor=blue,citecolor=blue,urlcolor=blue]{hyperref}
\newtheorem{conjecture}{Conjecture}
\newtheorem{lemma}{Lemma}
\newtheorem{proposition}{Proposition}
\newcommand{\Q}{\mathbb{Q}}\newcommand{\Z}{\mathbb{Z}}\newcommand{\F}{\mathbb{F}}
\newcommand{\sym}[1]{\Big[\frac{#1}{p}\Big]}
\begin{document}
\title[Predicting the rational numbers in Beilinson's conjecture]{Predicting the rational numbers in Beilinson's conjecture for elliptic curves}
\author{Mathew Rogers}
\email{m.rogers@alumni.ubc.ca}
\date{December 2026}
\begin{abstract}
Beilinson's conjecture predicts that the regulator of an element of $K_2$ of an elliptic curve
$E$ over $\Q$ is a rational multiple of $L'(E,0)$, but it does not say which rational number.
Boyd's conjecture $m(k+x+1/x+y+1/y)=r_k\,L'(E_k,0)$ is the best known special case.  We observe
that $r_k$ modulo a prime $p$ is a ratio of two finite sums: a truncation of the series for the
Mahler measure, which is a coefficient of a Frobenius difference of the polynomial, and a sum of
modular symbols of $E_k$.  This holds in all $2787$ cases we tested, at ordinary and at
supersingular primes, and it gives a prediction for $r_k$ by finite arithmetic.  The same
congruence describes the rational numbers attached to elliptic dilogarithms of torsion points of
order $3$ to $7$, including $32$ of the $36$ relations in the tables of Bloch and Grayson.  A
first experiment suggests an analogue for curves of genus $2$.  All the congruences are
conjectural.
\end{abstract}
\maketitle

\section{Introduction}

Let $E$ be an elliptic curve over $\Q$ of conductor $N$.  Beilinson's conjecture \cite{Be}, in the
form corrected by Bloch and Grayson \cite{BG}, concerns the group $K_2(E)_{\Z}$ of elements of
$K_2$ of the function field of $E$ whose tame symbols vanish and which extend to a regular model
of $E$ over $\Z$.  There is a regulator map from this group to $\mathbb R$, and the conjecture says
that the group has rank one and that for every non-torsion element $\xi$
\begin{equation}\label{eq:beilinson}
 \operatorname{reg}(\xi)=r\,L'(E,0),\qquad r\in\Q^\times .
\end{equation}
By the functional equation the derivative of $L(E,s)$ at $s=0$ is $w\,N\,L(E,2)/(4\pi^2)$, where
$w=\pm1$ is the root number of $E$, so this is a formula for $L(E,2)$.  The conjecture explains
why $r$ should be rational, but it does not say what it is.

Here $L'(E,0)$ is the derivative itself, so it has the sign of $w$.  The regulators that occur
below are positive, so $r$ is negative exactly when $w=-1$; these are the minus signs in Boyd's
tables \cite{Bo}.

The best known examples come from Mahler measures.  The Mahler measure of a Laurent polynomial
$P(x,y)$ is the average of $\log|P|$ over the torus:
\[
 m(P)=\frac1{(2\pi i)^2}\int_{|x|=|y|=1}\log|P(x,y)|\,\frac{dx}{x}\frac{dy}{y}.
\]
Deninger \cite{De} observed that when $P=0$ is an elliptic curve $E$, the number $m(P)$ is often
the regulator of the element $\{x,y\}$ of $K_2(E)$.  Boyd then carried out a large numerical
study \cite{Bo} and found hundreds of identities of the form \eqref{eq:beilinson}.  His first
family is the following.  Let $k$ be a positive integer, $k\ne4$, let
\[
 P_k(x,y)=k+x+\frac1x+y+\frac1y ,
\]
and let $E_k: y^2=x^3+(k^2-8)x^2+16x$, an elliptic curve isomorphic to the curve $P_k=0$.  Boyd
conjectured that
\begin{equation}\label{eq:boyd}
 m(P_k)=r_k\,L'(E_k,0),\qquad r_k\in\Q .
\end{equation}
This is the case $E=E_k$, $\xi=\{x,y\}$ of \eqref{eq:beilinson}; see \cite{RV}.  It is proved for a
handful of $k$ (see \cite{BZ}) and open in general.

Boyd remarked that the conjectures ``express no opinion about the value of the rational
number''.  In every other respect the identities are completely explicit, so the numbers $r_k$ are
the one part of Boyd's conjectures for which there is no prediction at all.  They look irregular:
$r_5=6$, $r_7=\frac12$, $r_{16}=11$, $r_{33}=-\frac1{204}$, $r_{42}=\frac1{544}$.
Table \ref{tab:rk} lists them for $k\le70$.  Numerical studies of such rational numbers include
\cite{BG,Bo,RV,DJZ,ABLR}.

In this note we report that $r_k$ can be predicted one prime at a time.  For each prime $p$ there
are two finite sums, one built from the polynomial and one from the modular form of $E_k$, whose
ratio is $r_k$ modulo $p$.  A rational number of bounded height is determined by its residues
modulo enough primes (Section \ref{sec:evidence}), so this predicts $r_k$ by finite arithmetic,
without evaluating either the Mahler measure or the $L$-function.  We have no proof, and the
congruence does not prove \eqref{eq:boyd}; but it can be checked exactly in any given case, and
we have checked it in a few thousand.

To state it, recall that for $k>4$
\begin{equation}\label{eq:series}
 m(P_k)=\log k-\sum_{n\ge1}\binom{2n}{n}^{2}\frac{k^{-2n}}{2n}.
\end{equation}
Fix a prime $p\ge5$ not dividing $Nk$.  We define two elements of $\F_p$.  The first is the series
\eqref{eq:series} cut off at $n=(p-1)/2$, with $\log k$ replaced by a Fermat quotient:
\begin{equation}\label{eq:M}
 M_p(k)=\frac{k^{p-1}-1}{p}-\sum_{n=1}^{(p-1)/2}\binom{2n}{n}^{2}\frac{k^{-2n}}{2n}.
\end{equation}
The second is a sum of modular symbols of $E_k$ (defined in Section \ref{sec:symbols}):
\begin{equation}\label{eq:T}
 S_p(k)=\sum_{a=1}^{p-1}a^{-1}\,\sym{a},
\end{equation}
where $a^{-1}$ is the inverse of $a$ modulo $p$.

\begin{conjecture}\label{conj:main}
Suppose $r_k$ is rational, and write $r_k=a_k/b_k$ in lowest terms.  Then for every prime $p\ge5$
not dividing $Nk$,
\begin{equation}\label{eq:lawab}
 a_k\,S_p(k)\equiv b_k\,e_k\,k\,M_p(k)\pmod p ,
\end{equation}
where $e_k=\frac12$ if $k\le3$ or $16\mid k$, and $e_k=1$ otherwise.
\end{conjecture}

When $p$ does not divide $b_k$ this says
\begin{equation}\label{eq:law}
 r_k\,S_p(k)\equiv e_k\,k\,M_p(k)\pmod p ,
\end{equation}
and we write the congruence in this shorter form from now on, here and for the other families,
with the understanding that it is to be multiplied by the denominator of $r$ when $p$ divides
that denominator.  (The modular symbols are $p$-integral in every case we computed.)

Both sums are elementary to compute: $M_p$ takes $p/2$ multiplications, and the modular symbols in
$S_p$ are produced by standard software.  Nothing transcendental enters.  The two sides of
\eqref{eq:boyd} have each been replaced by a finite shadow: $M_p$ is the series for the Mahler
measure with its tail removed, and $S_p$, as we explain below, is a value of the $L$-function of
$E_k$ twisted by a character of conductor $p$.  Whenever $S_p(k)\not\equiv0$ the law can be solved
for $r_k$:
\[
 r_k\equiv\frac{e_k\,k\,M_p(k)}{S_p(k)}\pmod p .
\]
The factor $e_k$ is only a normalisation: it is the ratio of two periods of $E_k$
(Section \ref{sec:symbols}).  Neither the conductor nor the root number appears in the
congruence, and yet it predicts the sign of $r_k$.  By the functional equation
(Lemma \ref{lem:fe}), $S_p(k)\equiv-w\,N\sum_aa\,\sym{a}$, so the congruence can also be written
with the sum $\sum_aa\,\sym{a}$, the conductor and the root number.

\subsection*{Example: $k=7$}
Here $N=231$ and Boyd's value is $r_7=\frac12$; the identity \eqref{eq:boyd} is not proved.
\begin{center}
\begin{tabular}{r|rrrrrrrrrrrrr}
$p$ & 5&13&17&19&23&29&31&37&41&43&47&53&59\\\hline
$M_p$ & 3&1&1&4&5&10&21&13&11&25&5&52&57\\
$S_p$ & 2&1&14&18&1&24&15&34&31&6&23&39&31\\
$7M_p/S_p$ & 3&7&9&10&12&15&16&19&21&22&24&27&30\\
$\frac12 \bmod p$ & 3&7&9&10&12&15&16&19&21&22&24&27&30
\end{tabular}
\end{center}
The last two rows agree.  Conversely, the Chinese remainder theorem applied to the fourth row
returns $\frac12$.

\subsection*{Outline}
Section \ref{sec:mahler} is about Mahler measures: it defines the modular symbols, gives the
evidence for Conjecture \ref{conj:main}, explains the primes in the denominators of $r_k$,
treats two more of Boyd's families, and explains how the congruence is related to the
$p$-adic Beilinson conjecture, which also suggests a version modulo $p^2$.  Section \ref{sec:BG} is
about the other classical source of examples of \eqref{eq:beilinson}, the elliptic dilogarithms
of torsion points studied by Bloch and Grayson.  There the element $\xi$ is supported on the
multiples of a rational torsion point, and we give a congruence of the same kind for points of
order $3$, $4$, $5$, $6$ and $7$.  Section \ref{sec:genus2} reports a first experiment for two
curves of genus $2$ from the tables of Dokchitser, de Jeu and Zagier.

\section{Mahler measures}\label{sec:mahler}

This section is about Conjecture \ref{conj:main} and its analogues for other families of Mahler
measures.

\subsection{Modular symbols}\label{sec:symbols}

Let $f=\sum a_nq^n$ be the newform of $E_k$, and let $i\,\Omega^-$ generate the purely imaginary
periods of the N\'eron differential of $E_k$, with $\Omega^->0$.  For a rational number $c$ put
\[
 [c]=\frac1{\Omega^-}\operatorname{Im}\Big(2\pi i\int_{i\infty}^{c}f(\tau)\,d\tau\Big).
\]
This is the \emph{minus modular symbol} of $E_k$ \cite{Ma,MSD,Cr}.  The integral is a period of
$f$ along a path joining two cusps, and by the theorem of Manin and Drinfeld such a period is a
rational multiple of $\Omega^-$; so $[c]$ is a rational number, with denominator bounded
independently of $c$.  It depends only on $c$ modulo $1$ and satisfies $[-c]=-[c]$.  It is
computed exactly, without any numerical integration, by Manin's continued fraction method; we used \texttt{eclib} through SageMath.  For $k=7$ and
$p=5$ the symbols $[a/5]$ are $0,2,-2,0$, and the inverses of $2$ and $3$ modulo $5$ are $3$ and $2$, so $S_5=3\cdot2-2\cdot2=2$.

The sum $S_p$ is an $L$-value in disguise.  By Birch's formula, for an odd character $\chi$
modulo $p$,
\[
 \sum_{a=1}^{p-1}\chi(a)\sym{a}=\frac{\tau(\chi)\,L(E_k,\bar\chi,1)}{i\,\Omega^-},
\]
with $\tau(\chi)$ the Gauss sum.  Taking $\chi=\omega^{-1}$, where $\omega$ is the Teichm\"uller
character ($\omega(a)\equiv a$), shows that $S_p$ is the algebraic part of $L(E_k,\omega,1)$
reduced modulo $p$.

The number $e_k$ is $H_k/\Omega^-$, where
$H_k=\frac{2\pi}{k}\,{}_2F_1(\frac12,\frac12;1;\frac{16}{k^2})$ is the period attached to the
series \eqref{eq:series}.  Numerically $e_k=\frac12$ when $16\mid k$ and $1$ otherwise, for
$5\le k\le70$.  For $k\le3$ the series for $H_k$ diverges, and $e_k=\frac12$ was found by
experiment.

\subsection{Evidence}\label{sec:evidence}

We computed $r_k$ to 20 digits from \eqref{eq:boyd} for $k\le70$ (Table \ref{tab:rk}) and then
tested \eqref{eq:law} exactly, for $56$ values of $k\le68$ and the primes $p<200$ not dividing
$Nk$ shown in the table.

\begin{center}
\begin{tabular}{lrr}
\toprule
 & cases $(k,p)$ & failures\\
\midrule
$18$ values of $k$ used to find the law, $29\le p<200$ & 665 & 0\\
$38$ further values of $k$, $29\le p<200$ & 1387 & 0\\
$44$ values of $k\le48$, $5\le p\le23$ & 227 & 0\\
\midrule
total & 2279 & 0\\
\bottomrule
\end{tabular}
\end{center}

The law, including its constant, was guessed from the first line.  The other lines were computed
afterwards with no changes, so they are genuine predictions.  A wrong value of $r_k$ would pass a given prime with probability about $1/p$.

We later recomputed everything in the cleared form \eqref{eq:lawab}, for all $67$ values
$k\le68$, $k\ne4$, and all primes $5\le p<200$ not dividing $Nk$.  This set contains the cases of
the table and is not independent of it.  There are $2787$ pairs $(k,p)$ and no failures.  They
break up as follows.
\begin{center}
\begin{tabular}{lr}
\toprule
ordinary primes, $a_p\not\equiv0$ & 2521\\
supersingular primes, $a_p=0$ & 266\\
\midrule
$p$ divides the denominator $b_k$ (then $S_p\equiv0$, as required) & 13\\
$p$ divides the numerator $a_k$ (then $M_p\equiv0$, as required) & 1\\
$S_p\equiv M_p\equiv0$ and $p\nmid a_kb_k$: the congruence holds trivially & 53\\
all other cases: $S_p\not\equiv0$, $M_p\not\equiv0$ & 2720\\
\bottomrule
\end{tabular}
\end{center}
Only the $53$ cases of simultaneous vanishing are satisfied automatically; the other $2734$ are
genuine tests.

The congruence can also be used to predict $r_k$.  The relevant fact is elementary: if $M$ is
a product of distinct primes and $c$ is a residue modulo $M$, there is at most one rational
number $a/b$ with $|a|,|b|\le\sqrt{M/2}$, $\gcd(b,M)=1$ and $a/b\equiv c\pmod M$, and the
Euclidean algorithm finds it.  For each $k$ we took the primes $p<200$ with
$S_p(k)\not\equiv0$, solved \eqref{eq:law} for $r_k$ modulo each of the first half of them,
combined the residues, and reconstructed $a/b$; primes with $S_p(k)\equiv0$ carry no information
about $r_k$ and are left out of this step.  In each of the $56$ rows the result is the number
$r_k$ of Table \ref{tab:rk}, and the remaining primes then confirm it.  For the open cases
$k=7,10,24$ this gives $\frac12,-\frac18,\frac18$.  We have no a priori bound for the height of
$r_k$, so the output of this procedure is a prediction and not a proof that $r_k$ has that
value, even granting the conjecture; the modulus was always far larger than the square of the
height found.

\begin{table}[h]
\small
\begin{tabular}{rrl@{\qquad}rrl@{\qquad}rrl}
\toprule
$k$ & $N$ & $r_k$ & $k$ & $N$ & $r_k$ & $k$ & $N$ & $r_k$\\
\midrule
1 & 15 & $1$ & 25 & 3045 & $-\tfrac{1}{16}$ & 48 & 429 & $-\tfrac{1}{2}$ \\
2 & 24 & $1$ & 26 & 17160 & $\tfrac{1}{128}$ & 49 & 5565 & $\tfrac{1}{24}$ \\
3 & 21 & $2$ & 27 & 2139 & $\tfrac{1}{12}$ & 50 & 2760 & $-\tfrac{1}{16}$ \\
5 & 15 & $6$ & 28 & 336 & $-\tfrac{1}{2}$ & 51 & 131835 & $\tfrac{1}{704}$ \\
6 & 120 & $\tfrac{1}{2}$ & 29 & 4785 & $-\tfrac{1}{24}$ & 52 & 4368 & $\tfrac{1}{24}$ \\
7 & 231 & $\tfrac{1}{2}$ & 30 & 26520 & $\tfrac{1}{240}$ & 53 & 21147 & $\tfrac{1}{80}$ \\
8 & 24 & $4$ & 31 & 3255 & $-\tfrac{1}{16}$ & 54 & 3480 & $-\tfrac{1}{24}$ \\
9 & 195 & $\tfrac{1}{2}$ & 32 & 42 & $3$ & 55 & 165495 & $\tfrac{1}{720}$ \\
10 & 840 & $-\tfrac{1}{8}$ & 33 & 35409 & $-\tfrac{1}{204}$ & 56 & 10920 & $-\tfrac{1}{64}$ \\
11 & 1155 & $-\tfrac{1}{8}$ & 34 & 38760 & $\tfrac{1}{256}$ & 57 & 184281 & $-\tfrac{1}{884}$ \\
12 & 48 & $2$ & 35 & 42315 & $\tfrac{1}{224}$ & 58 & 21576 & $-\tfrac{1}{120}$ \\
13 & 663 & $-\tfrac{1}{4}$ & 36 & 240 & $\tfrac{1}{2}$ & 59 & 68145 & $-\tfrac{1}{288}$ \\
14 & 840 & $\tfrac{1}{8}$ & 37 & 50061 & $-\tfrac{1}{208}$ & 60 & 1680 & $\tfrac{1}{12}$ \\
15 & 3135 & $-\tfrac{1}{24}$ & 38 & 54264 & $\tfrac{1}{288}$ & 61 & 226005 & $\tfrac{1}{896}$ \\
16 & 15 & $11$ & 39 & 58695 & $\tfrac{1}{336}$ & 62 & 237336 & $\tfrac{1}{1184}$ \\
17 & 4641 & $-\tfrac{1}{24}$ & 40 & 1320 & $-\tfrac{1}{8}$ & 63 & 83013 & $-\tfrac{1}{396}$ \\
18 & 1848 & $-\tfrac{1}{16}$ & 41 & 22755 & $\tfrac{1}{112}$ & 64 & 510 & $\tfrac{1}{4}$ \\
19 & 6555 & $-\tfrac{1}{40}$ & 42 & 73416 & $\tfrac{1}{544}$ & 65 & 273585 & $\tfrac{1}{1056}$ \\
20 & 240 & $\tfrac{1}{2}$ & 43 & 78819 & $-\tfrac{1}{312}$ & 66 & 286440 & $-\tfrac{1}{1984}$ \\
21 & 1785 & $-\tfrac{1}{12}$ & 44 & 2640 & $-\tfrac{1}{16}$ & 67 & 99897 & $\tfrac{1}{336}$ \\
22 & 3432 & $\tfrac{1}{24}$ & 45 & 4305 & $\tfrac{1}{24}$ & 68 & 816 & $-\tfrac{1}{4}$ \\
23 & 1311 & $\tfrac{1}{6}$ & 46 & 19320 & $\tfrac{1}{128}$ & 69 & 327405 & $\tfrac{1}{1808}$ \\
24 & 840 & $\tfrac{1}{8}$ & 47 & 103071 & $-\tfrac{1}{416}$ & 70 & 341880 & $-\tfrac{1}{1920}$ \\
\bottomrule
\end{tabular}
\caption{$r_k=m(k+x+1/x+y+1/y)/L'(E_k,0)$, recognised from 20-digit values, and the conductor $N$ of $E_k$.}\label{tab:rk}
\end{table}

\subsection{The denominators of $r_k$}

Let $p\ge5$ be a prime not dividing $Nk$.  If $p$ divides the denominator $b_k$, then
\eqref{eq:lawab} forces $S_p(k)\equiv0$: the twisted $L$-value $L(E_k,\omega,1)$ vanishes
modulo $p$.  If $p$ divides the numerator $a_k$, it forces $M_p(k)\equiv0$.  These are necessary
conditions only.  The converse can fail: if $S_p(k)\equiv0$ then either $p$ divides $b_k$ or
$M_p(k)\equiv0$ as well, and in the second case the congruence modulo $p$ says nothing about
$r_k$.  For $k\le68$ there are $14$ pairs $(k,p)$ with $p\ge5$, $p\nmid Nk$ and $p$ dividing
$a_k$ or $b_k$, and the required vanishing occurs in all of them.  Seven of them:
\begin{center}
\begin{tabular}{rll}
\toprule
$k$ & $r_k$ & observed\\
\midrule
16 & $11$ & $M_{11}\equiv0$\\
33 & $-1/204=-1/(12\cdot17)$ & $S_{17}\equiv0$\\
37 & $-1/208=-1/(16\cdot13)$ & $S_{13}\equiv0$\\
41 & $1/112=1/(16\cdot7)$ & $S_{7}\equiv0$\\
42 & $1/544=1/(32\cdot17)$ & $S_{17}\equiv0$\\
57 & $-1/884=-1/(4\cdot13\cdot17)$ & $S_{13}\equiv S_{17}\equiv0$\\
\bottomrule
\end{tabular}
\end{center}
(The other seven are $(k,p)=(47,13)$, $(53,5)$, $(58,5)$, $(61,7)$, $(62,37)$, $(63,11)$,
$(65,11)$, all with $p\mid b_k$.)  The primes in the table divide neither $N$ nor $k(k^2-16)$ nor
the modular degree of $E_k$, and we know no
formula for them in terms of local data.  The law says where they come from.  The situation is
reminiscent of Kummer's criterion: $p$ divides the class number of $\Q(\zeta_p)$ if and only if
it divides the numerator of one of the Bernoulli numbers $B_2,B_4,\dots,B_{p-3}$, which are
values of Dirichlet $L$-functions of powers of $\omega$.  Here $p$ divides the denominator of $r_k$ only when it divides the value
$L(E_k,\omega,1)$, and it divides the numerator only when it divides the truncated Mahler
measure $M_p(k)$.

The vanishing of $S_p$ is not rare, but it usually does not signal a denominator.  In the
$2787$ cases of Section \ref{sec:evidence}, $S_p(k)\equiv0$ occurs $66$ times.  In $13$ of these
$p$ divides $b_k$.  In the other $53$ the sum $M_p(k)$ vanishes as well, as the congruence
requires, and $p$ divides neither $a_k$ nor $b_k$.  So the two finite sums vanish together far
more often than either prime divisibility occurs, and at such a prime the congruence modulo $p$
carries no information about $r_k$.  The congruence modulo $p^2$ of Section \ref{sec:p2} does.
We examined the nine such cases with $k\le40$, $p<24$ and $a_p\not\equiv0$.  In eight of them the
two sums $M'$ and $S'$ of Section \ref{sec:p2} are each divisible by $p$ exactly once, and the
congruence modulo $p^2$ holds, which is then a genuine test of $r_k$ modulo $p$.  In the ninth
($k=38$, $p=5$) both vanish modulo $p^2$.  This suggests that the exact statement is
$v_p(r_k)=v_p(\text{regulator side})-v_p(L\text{-side})$ for the $p$-adic quantities whose
reductions are $M_p$ and $S_p$, but we have tested this only in these cases.

\subsection{Other families}\label{sec:families}

Nothing above is special to Boyd's family.  Let $P$ be a Laurent polynomial with integer
coefficients whose Newton polygon has the origin as its only interior lattice point and whose
edge polynomials are products of cyclotomic polynomials (so that $k-P$ is tempered and
$\{x,y\}$ has trivial tame symbols), and suppose $k-P=0$ defines an elliptic curve $E_k$.  Let
$c_n$ be the constant term of $P^n$, and put
\[
 G(k)=\sum_{n\ge0}c_nk^{-n},\qquad e_k=\frac{2\pi\,G(k)/|k|}{\Omega^-},\qquad
 M_p(k)=\frac{k^{p-1}-1}{p}-\sum_{n=1}^{p-1}\frac{c_n}{n}k^{-n}\in\F_p .
\]
Both $2\pi G(k)/|k|$ and $\Omega^-$ are periods of holomorphic differentials on $E_k$ with
rational coefficients, and in the examples their ratio $e_k$ is rational: it is $1$, $\frac12$
or $\frac13$.  (A ratio of two periods is rational when the two cycles are proportional in
homology; we have not proved this for the cycle that gives $G$, and we use $e_k$ as it is found
numerically.)
\begin{conjecture}\label{conj:families}
If $m(k-P)=r_k\,L'(E_k,0)$ with $r_k$ rational, then for all primes $p\nmid 6Nk$ not dividing the
denominator of $e_k$
\[
 r_k\,S_p(k)\equiv e_k\,|k|\,M_p(k)\pmod p .
\]
\end{conjecture}
For $P=-(x+1/x+y+1/y)$ the constant terms are
\begin{equation}\label{eq:cboyd}
 c_{2n}=\binom{2n}{n}^{2},\qquad c_{2n+1}=0,
\end{equation}
so $M_p(k)$ is the sum \eqref{eq:M}, and this is Conjecture \ref{conj:main}.  We tested
two more of Boyd's families, with nothing refitted.  For the Hesse family $x^3+y^3+1-kxy$, where
$P=(x^3+y^3+1)/xy$,
\begin{equation}\label{eq:chesse}
 c_{3n}=\frac{(3n)!}{n!^3}=\binom{3n}{n}\binom{2n}{n},\qquad c_n=0\ \text{ if } 3\nmid n,
\end{equation}
and for $(1+x)(1+y)(x+y)-kxy$, where $P=(1+x)(1+y)(x+y)/xy$, the $c_n$ are the Franel numbers
\begin{equation}\label{eq:cfranel}
 c_n=\sum_{j=0}^{n}\binom{n}{j}^{3}=2,\ 10,\ 56,\ 346,\dots
\end{equation}
The results:
\begin{center}
\begin{tabular}{llrrl}
\toprule
family & values of $k$ & cases & failures & $e_k\ne1$\\
\midrule
$x^3+y^3+1-kxy$ & $-12,\dots,-4$ and $4,\dots,15$ & 430 & 0 & $e_{-6}=e_{12}=\frac13$\\
$(1+x)(1+y)(x+y)-kxy$ & $-16,\dots,-9$ and $9,\dots,18$ & 375 & 0 & $e_{\pm16}=\frac12$\\
\bottomrule
\end{tabular}
\end{center}
For example $r_5=7$ ($N=14$) and $r_{-8}=1$ ($N=77$) in the first family, and $r_{16}=3$ ($N=34$)
in the second.

\subsection{The finite sum as a Frobenius difference}\label{sec:frob}

The sum $M_p(k)$ has a description that does not mention series or truncation.  Let $P$ be as in
Section \ref{sec:families}, write $P^{(p)}(x,y)=P(x^p,y^p)$ and $\Omega(u)=\sum_{n\ge0}c_nu^n$, and
let
\[
 \Lambda_p(u)=\frac{(1-uP)^p-(1-u^pP^{(p)})}{p},
\]
a Laurent polynomial in $x,y$ with integer coefficients, of degree $p$ in $u$.  We call it the
Frobenius difference of $1-uP$.  Write $\operatorname{CT}$ for the constant term in $x,y$.

\begin{proposition}\label{prop:fd}
For every odd prime $p$,
\[
 \operatorname{CT}\Lambda_p(u)\equiv N_p(u):=-\sum_{n=1}^{p-1}\frac{c_n}{n}u^n-\frac{c_p-c_1}{p}\,u^p\pmod p .
\]
In particular, if $c_p\equiv c_1\pmod{p^2}$ then
$M_p(k)\equiv\frac{k^{p-1}-1}{p}+\operatorname{CT}\Lambda_p(1/k)$.
\end{proposition}
\begin{proof}
Expand $(1-uP)^p$ by the binomial theorem, take constant terms, and use
$\frac1p\binom pn\equiv(-1)^{n-1}/n\pmod p$ for $0<n<p$ and
$\operatorname{CT}P^{(p)}=c_1$.  (For $p=2$ the coefficient of $u^2$ is $(c_2+c_1)/2$, which differs
from the formula by $c_2$.)
\end{proof}

The congruence $c_p\equiv c_1\pmod{p^2}$ holds for the four families of this paper and all
$p<24$ (it is a known supercongruence for the Franel and Ap\'ery numbers).  For
$P=-(x+1/x+y+1/y)$ the proposition says that $k\,M_p(k)$ is the coefficient of $(xy)^p$ in
$(F^p-F(x^p,y^p))/p$, where $F=kxy+x^2y+xy^2+x+y$.

The next statement explains why truncation at $p$ is the right operation, and what replaces it
when there is no Laurent polynomial (Section \ref{sec:seven}).  Put $\gamma_n=-c_n/n$ if
$p\nmid n$ and $\gamma_{pm}=-(c_{pm}-c_m)/(pm)$; these are the coefficients of
$G(u)-\frac1pG(u^p)$, where $G(u)=-\sum_{n\ge1}c_nu^n/n$ is the series for the Mahler measure
without its logarithm.

\begin{proposition}\label{prop:dwork}
Let $p$ be an odd prime, and suppose that for every lattice point $v$ on the boundary of the
Newton polygon of $P$ the coefficient of $x^{pv}$ in $P^p$ is congruent modulo $p^2$ to the
coefficient of $x^v$ in $P$.  Then the $\gamma_n$ are $p$-integral and
\[
 \sum_{n\ge1}\gamma_nu^n\equiv N_p(u)\,\Omega(u^p)\pmod p .
\]
\end{proposition}
\begin{proof}
We have $\sum_{n\ge1}c_nu^n/n=-\operatorname{CT}\log(1-uP)$, and
$\operatorname{CT}\big((P^{(p)})^m\big)=c_m$.  Hence
\[
 \sum_{n\ge1}\gamma_nu^n=\operatorname{CT}\Big[\log(1-uP)-\frac1p\log\big(1-u^pP^{(p)}\big)\Big]
 =\frac1p\operatorname{CT}\log\Big(1+\frac{p\,\Lambda_p(u)}{1-u^pP^{(p)}}\Big).
\]
Since $p^{j-1}/j$ is $p$-integral and divisible by $p$ for $j\ge2$, the right side is
$p$-integral and congruent modulo $p$ to
$\operatorname{CT}\big[\Lambda_p(u)\sum_{m\ge0}u^{pm}(P^{(p)})^m\big]$.  The exponents of
$(P^{(p)})^m$ are divisible by $p$, and those of $\Lambda_p$ lie in $p$ times the Newton polygon.
So only the monomials $x^{pv}$ of $\Lambda_p$ matter, with $v$ a lattice point of the polygon:
$v=0$ or $v$ on the boundary.  For $v$ on the boundary only the term $(-uP)^p$ of $(1-uP)^p$
reaches $x^{pv}$, and the coefficient of $x^{pv}$ in $\Lambda_p$ is $-u^p$ times a number which
vanishes modulo $p$ by hypothesis.  What remains is
$\operatorname{CT}\Lambda_p(u)\cdot\sum_mc_mu^{pm}$, and Proposition \ref{prop:fd} applies.
\end{proof}

The hypothesis holds for the four families and all $p<24$; we also checked the conclusion
directly to order $u^{6p}$.  The proposition says that the Frobenius-corrected series
$G(u)-\frac1pG(u^p)$, divided by $\Omega(u^p)$, is modulo $p$ a polynomial of degree at most
$p$, namely the constant term of the Frobenius difference.  So $M_p(k)$ is the value at $u=1/k$
of a Frobenius-corrected regulator series divided by a Frobenius-twisted period, and Mahler
measures and binomial coefficients are incidental.

\subsection{Where the congruence comes from}

{\sloppy Three statements should be kept apart.
\begin{itemize}
\item[(R)] The real Beilinson conjecture: the real regulator of $\{x,y\}\in K_2(E_k)$ is
$r_k\,L'(E_k,0)$ with $r_k\in\Q$.  This is Boyd's conjecture \eqref{eq:boyd}.
\item[(P)] The $p$-adic Beilinson conjecture, in the form studied numerically by Asakura and
Chida \cite{AC}: the $p$-adic (syntomic) regulator of the same element is a rational multiple
$r_k^{(p)}$ of the $p$-adic $L$-value $L_p(E_k,\omega^{-1},0)$.
\item[(C)] The comparison: $r_k^{(p)}=r_k$, once the periods on the two sides are normalised
compatibly.
\end{itemize}
Conjecture \ref{conj:main} has the shape of what (P) and (C) together say modulo $p$, at primes
with $a_p=a_p(E_k)\not\equiv0\pmod p$; we have not derived the constant, as explained below.  It
does not follow from (R), and it does not imply (R): the conjecture as we state it assumes only
that $r_k$ is rational, and so asserts more than the existing conjectures do.  The passage from
(P) and (C) to the congruence uses two facts.

The first is about the regulator.  Asakura \cite{As} expressed the $p$-adic regulator for this
family by a $p$-adic hypergeometric function and showed that modulo $p$ it is a ratio of
truncated sums.  At the point $16/k^2$ the numerator is $-2M_p(k)$ and the denominator is
$\sum_{n\le(p-1)/2}\binom{2n}{n}^2k^{-2n}\equiv a_p$.

The second is about the $L$-value.  $L_p(E_k,\omega^{-1},0)$ is the integral of $x^{-1}$ against
the Mazur--Swinnerton-Dyer measure \cite{MSD}, whose values are modular symbols; modulo $p$ it is
$a_p^{-1}\sum_aa^{-1}[a/p]=a_p^{-1}S_p$.  The functional equation relates $S_p$ to the sum with
$a$ in place of $a^{-1}$:

\begin{lemma}\label{lem:fe}
Let $E$ be an elliptic curve over $\Q$ of conductor $N$ and root number $w$, and let $p\nmid N$ be
a prime.  For $1\le a<p$ let $a'$ be the inverse of $-Na$ modulo $p$.  Then $[a/p]=w\,[a'/p]$, and
therefore
\[
 \sum_{a=1}^{p-1}a^{-1}\sym{a}\equiv-w\,N\sum_{a=1}^{p-1}a\,\sym{a}\pmod p .
\]
\end{lemma}
\begin{proof}
The newform satisfies $f(-1/N\tau)\,d(-1/N\tau)=-w\,f(\tau)\,d\tau$, so
$\int_{i\infty}^{a/p}f\,d\tau=-w\int_{0}^{-p/Na}f\,d\tau$.  Write $Naa'+1=pm$.  The matrix
$\gamma=\big(\begin{smallmatrix}m&a'\\ Na&p\end{smallmatrix}\big)$ lies in $\Gamma_0(N)$, sends
$0$ to $a'/p$ and $-p/Na$ to $i\infty$.  Hence
$\int_{0}^{-p/Na}f\,d\tau=\int_{a'/p}^{i\infty}f\,d\tau$, and
$\int_{i\infty}^{a/p}f\,d\tau=w\int_{i\infty}^{a'/p}f\,d\tau$.  For the second statement
substitute $a\equiv-(Na')^{-1}$.
\end{proof}

We checked the first statement of the lemma numerically for ten curves and all $p<60$.

Putting the two facts into (P) and (C), the factors $a_p$ cancel and \eqref{eq:law} remains.
What is not derived here is the constant: we have not traced the normalisations of the regulator
and of the periods through \cite{As,AC,MSD}, so the value of $e_k$, and the sign, rest on the
numerical evidence and not on this argument.  In particular the sign of $r_k$, which the
congruence predicts correctly in every case, is not explained by it.  For $k=2$ statement (P) is a theorem of Asakura
\cite{As}, using \cite{Br1} and \cite{RZ1}.\par}

\subsection{Supersingular primes}\label{sec:ss}

The derivation above divides by $a_p$, so it says nothing when $a_p\equiv0\pmod p$.  For $p\ge5$
this means $a_p=0$: the prime is supersingular.  The congruence \eqref{eq:lawab} itself does not
involve $a_p$, and it holds at supersingular primes exactly as at ordinary ones: in all $266$
supersingular cases among the $2787$ of Section \ref{sec:evidence}.  We have no explanation.  At
a supersingular prime there is no unit root, the $p$-adic $L$-function of Mazur and
Swinnerton-Dyer is not bounded, and statement (P) has to be replaced by something else; the
congruence suggests that whatever replaces it has the same reduction modulo $p$.  One piece of
evidence that the natural statement is integral and does not involve the unit root: $k\,M_p(k)$
is the reduction modulo $p$ of the coefficient of $(xy)^p$ in
\[
 \frac{F(x,y)^p-F(x^p,y^p)}{p},\qquad F=xy\,P_k=kxy+x^2y+xy^2+x+y ,
\]
an expression in which ordinary and supersingular primes are not distinguished.  We regard the
supersingular case as an observation that goes beyond what the $p$-adic Beilinson conjecture, as
currently formulated, predicts.

\subsection{Modulo $p^2$}\label{sec:p2}

For primes with $a_p=a_p(E_k)\not\equiv0\pmod p$ the law has a sharper form.  Let
$\alpha\equiv a_p-p/a_p\pmod{p^2}$, $b_n=\binom{2n}{n}^2k^{-2n}$ and $q=(k^{p-1}-1)/p$, and define
in $\Z/p^2$
\begin{align*}
 M'&=q-\frac{p\,q^2}{2}-\sum_{n=1}^{p^2-1}\frac{b_n}{2n}+\frac1p\sum_{m=1}^{p-1}\frac{b_m}{2m},
 \qquad H'=\sum_{n=0}^{p^2-1}b_n,\\
 S'&=\sum_{\substack{1\le a<p^2\\ p\nmid a}}a^{-1}\Big(\alpha^{-2}\Big[\frac a{p^2}\Big]-\alpha^{-3}\Big[\frac ap\Big]\Big).
\end{align*}
\begin{conjecture}\label{conj:p2}
For primes $p\ge5$ not dividing $Nk$ with $a_p\not\equiv0\pmod p$,
\[
 e_k\,k\,\Big(1-\frac p\alpha\Big)M'\equiv r_k\,H'\,S'\pmod{p^2}.
\]
\end{conjecture}
Modulo $p$ this is \eqref{eq:law}.  It was written down from the explanation in the previous
section, not fitted, and it holds in all $229$ cases tested ($46$ values of $k\le48$, $p<30$).

\section{Elliptic dilogarithms and the tables of Bloch and Grayson}\label{sec:BG}

The first numerical tests of \eqref{eq:beilinson} were made by Bloch and Grayson \cite{BG}, ten years
before Boyd, and without Mahler measures.  Let $E$ be an elliptic curve over $\Q$ whose real
points form one component, write $E(\mathbb C)=\mathbb C^\times/q^{\Z}$ with $q$ real, and let $P$
be a rational torsion point of order $d$, corresponding to a root of unity $\zeta$.  The
\emph{elliptic dilogarithm} is
\[
 D_q(z)=\sum_{n\in\Z}D(zq^n),\qquad D(z)=\operatorname{Im}\operatorname{Li}_2(z)+\arg(1-z)\log|z| ,
\]
where $D$ is the Bloch--Wigner dilogarithm.  Bloch had shown that the numbers $\pi D_q(\zeta^j)$
are regulators of elements of $K_2$ of $E$ supported on the multiples of $P$.  Grayson's tables
list $41$ curves of conductor at most $180$ with $d$ between $3$ and $12$, and for each one the
integer relations found by computer between $N\,L(E,2)$ and the numbers $d\,\pi D_q(\zeta^j)$,
$1\le j<d/2$.  For example, for the curve $11A$ with $d=5$ the table gives
\[
 N\,L(E,2)=-10\,\pi D_q(\zeta^2),\qquad 2\,D_q(\zeta)+3\,D_q(\zeta^2)=0 .
\]
The discovery of the paper is that the number of relations depends on the bad reduction: each
prime at which $P$ meets a non-identity component of a fibre of type $I_m$ imposes a condition,
and when there are too many conditions there is no relation with $L(E,2)$ at all.  This led to
the corrected form of the conjectures of Bloch and Beilinson.  We recomputed the tables: all
$36$ rows that contain a relation hold to $12$ digits, each for exactly one curve of the given
conductor in Cremona's tables.

In the rest of this section we take the torsion orders one at a time.  For each order $d$ from $3$
to $7$ there is a one-parameter family containing every pair $(E,P)$ with $P$ of order $d$, a
combination $m^*$ of the numbers $D_q(\zeta^j)$ which is a rational multiple $r$ of $L'(E,0)$ at
integral values of the parameter, and a congruence for $r$ of the same shape as
Conjecture \ref{conj:main}.

\subsection{Points of order $4$}

For points of order $4$ numbers of this kind are covered by our congruences, because every pair
$(E,P)$ with $P$ of order $4$ occurs in Boyd's family once $k^2$ is allowed to be any rational
number.  For
$t\in\Q$, $t\ne0,16$, let
\[
 C_t:\ y^2=x^3+t(t-8)x^2+16t^2x,\qquad P=(4t,4t^2).
\]
Then $P$ has order $4$, and every elliptic curve over $\Q$ with a rational point $Q$ of order
$4$ is some $C_t$ with $Q=\pm P$; the parameter $t$ is a coordinate on the modular curve $X_1(4)$.
(A curve with several such points appears several times: $C_{18}$ and $C_{-2}$ are the same
curve of conductor $24$.)  When
$t=k^2$ the curve $C_t$ is $E_k$.  In general $C_t$ is the twist by $t$ of the curve
$\sqrt t+x+1/x+y+1/y=0$, and Deninger's method \cite{RV,LR} gives
\begin{equation}\label{eq:DE}
 m\big(\sqrt t+x+1/x+y+1/y\big)=\frac4\pi\,|D_{C_t}(P)| .
\end{equation}
So the ratio considered by Bloch and Grayson is a Boyd number:
\[
 \frac{|D_{C_t}(P)|}{\pi\,L'(C_t,0)}=\frac{r_t}{4},\qquad r_t=\frac{m(\sqrt t+x+1/x+y+1/y)}{L'(C_t,0)} .
\]
We checked \eqref{eq:DE} to 12 digits for the $63$ integers $t$ with $-24\le t\le40$, and in each
case $r_t$ is a rational number of small height (Table \ref{tab:BG}).  For $t=1/2$ and
$t=1/4$ the identity \eqref{eq:DE} still holds but $r_t$ is not recognisably rational: this is
the integrality condition of Bloch and Grayson, which here seems to be the condition that $t$ be
an integer.

Grayson's tables contain three entries with $d=4$, and they fit this picture.  The curve $15A$
is $C_1$, and its table entry $N\,L(E,2)=16\,\pi D_q(\zeta)$ is the statement $r_1=1$, that is,
Boyd's formula $m(1+x+1/x+y+1/y)=L'(E,0)$ for conductor $15$.  The curve $17C$ is $C_{256/17}$;
the table records no relation for it and one condition at the prime $17$, where $t$ is not
integral.  The third entry, $15F$, also has no relation; the only other curve of conductor $15$
with one real component and a point of order $4$ is $C_{256/25}$.  The remaining entries of the
tables have $d=3$ or $d\ge5$.

The congruence extends to this family.  For a prime $p\ge5$ not dividing $Nt$ let
\[
 M_p(t)=\frac{t^{p-1}-1}{2p}-\sum_{n=1}^{(p-1)/2}\binom{2n}{n}^{2}\frac{t^{-n}}{2n}\in\F_p ,
\]
which is \eqref{eq:M} with $k^2$ replaced by $t$, and let $S_p(t)=\sum_aa^{-1}[a/p]$ be the sum of
minus modular symbols of $C_t$.
\begin{conjecture}\label{conj:BG}
Let $t\ne0,16$ be an integer, and let $N$ be the conductor of $C_t$.  If $r_t$ is rational, then
for every prime $p\ge5$ not dividing $Nt$,
\[
 r_t\,S_p(t)\equiv\varepsilon_t\,M_p(t)\pmod p,\qquad \varepsilon_t=\frac{\delta\,|t|}{u_t},
\]
where $u_t$ is the positive integer with $\Delta(C_t)=u_t^{12}\,\Delta_{\min}$, the ratio of the
discriminant of the equation above to the minimal discriminant, and $\delta=1$ if $0<t<16$,
$\delta=2$ otherwise.
\end{conjecture}
For $t=k^2$ this is Conjecture \ref{conj:main}, and it gives a formula for the constant there:
$e_k=\delta k/u_{k^2}$.  The number $\delta$ is the number of connected components of
$C_t(\mathbb R)$.

We tested Conjecture \ref{conj:BG} for the $63$ integers $t$ above and all primes $5\le p<100$:
it holds in all $1369$ cases.  The formula for $\varepsilon_t$ was found from $18$ of these
values of $t$ and then held for the other $45$.  In every row the Chinese remainder theorem,
applied to half of the primes, returns the value of $r_t$ in the table.  The table includes
negative $t$, where the Mahler measure is that of a polynomial with the imaginary coefficient
$\sqrt t$, and non-square positive $t$; in both cases the minus symbol is still the right one.

\begin{table}[h]
\small
\begin{tabular}{rrl@{\qquad}rrl@{\qquad}rrl}
\toprule
$t$ & $N$ & $r_t$ & $t$ & $N$ & $r_t$ & $t$ & $N$ & $r_t$\\
\midrule
$-24$ & 1440 & $\frac{1}{24}$ & $-3$ & 171 & $\frac{1}{4}$ & $20$ & 200 & $\frac{1}{4}$ \\
$-23$ & 20631 & $-\frac{1}{224}$ & $-2$ & 24 & $\frac{3}{2}$ & $21$ & 2205 & $\frac{1}{32}$ \\
$-22$ & 18392 & $-\frac{1}{272}$ & $-1$ & 17 & $2$ & $22$ & 2904 & $-\frac{1}{48}$ \\
$-21$ & 16317 & $\frac{1}{160}$ & $1$ & 15 & $1$ & $23$ & 3703 & $\frac{1}{40}$ \\
$-20$ & 600 & $-\frac{1}{8}$ & $2$ & 56 & $\frac{1}{4}$ & $24$ & 288 & $-\frac{1}{4}$ \\
$-19$ & 12635 & $-\frac{1}{144}$ & $3$ & 117 & $-\frac{1}{4}$ & $25$ & 15 & $6$ \\
$-18$ & 408 & $\frac{1}{8}$ & $4$ & 24 & $1$ & $26$ & 6760 & $-\frac{1}{112}$ \\
$-17$ & 9537 & $-\frac{1}{96}$ & $5$ & 275 & $-\frac{1}{8}$ & $27$ & 99 & $\frac{3}{4}$ \\
$-16$ & 32 & $2$ & $6$ & 360 & $\frac{1}{16}$ & $28$ & 1176 & $\frac{1}{16}$ \\
$-15$ & 6975 & $\frac{1}{96}$ & $7$ & 147 & $\frac{1}{4}$ & $29$ & 10933 & $\frac{1}{120}$ \\
$-14$ & 5880 & $\frac{1}{96}$ & $8$ & 32 & $1$ & $30$ & 12600 & $-\frac{1}{192}$ \\
$-13$ & 4901 & $\frac{1}{72}$ & $9$ & 21 & $2$ & $31$ & 14415 & $-\frac{1}{144}$ \\
$-12$ & 504 & $-\frac{1}{8}$ & $10$ & 600 & $\frac{1}{16}$ & $32$ & 64 & $1$ \\
$-11$ & 363 & $\frac{1}{4}$ & $11$ & 605 & $-\frac{1}{12}$ & $33$ & 18513 & $\frac{1}{192}$ \\
$-10$ & 2600 & $-\frac{1}{48}$ & $12$ & 72 & $\frac{1}{2}$ & $34$ & 6936 & $\frac{1}{96}$ \\
$-9$ & 15 & $5$ & $13$ & 507 & $-\frac{1}{8}$ & $35$ & 23275 & $\frac{1}{240}$ \\
$-8$ & 96 & $\frac{1}{2}$ & $14$ & 392 & $-\frac{1}{8}$ & $36$ & 120 & $\frac{1}{2}$ \\
$-7$ & 1127 & $\frac{1}{16}$ & $15$ & 225 & $\frac{1}{4}$ & $37$ & 28749 & $-\frac{1}{288}$ \\
$-6$ & 792 & $-\frac{1}{16}$ & $17$ & 289 & $-\frac{1}{4}$ & $38$ & 31768 & $-\frac{1}{368}$ \\
$-5$ & 525 & $-\frac{1}{8}$ & $18$ & 24 & $\frac{5}{2}$ & $39$ & 34983 & $\frac{1}{320}$ \\
$-4$ & 40 & $1$ & $19$ & 1083 & $\frac{1}{12}$ & $40$ & 2400 & $\frac{1}{32}$ \\
\bottomrule
\end{tabular}
\caption{$r_t=m(\sqrt t+x+1/x+y+1/y)/L'(C_t,0)$ and the conductor $N$ of $C_t$.  For the point $P$
of order $4$, $|D_{C_t}(P)|/(\pi L'(C_t,0))=r_t/4$.}\label{tab:BG}
\end{table}

\subsection{Points of order $5$}
Eleven of Grayson's entries have $d=5$, and all of them lie in one of Boyd's families
\cite[Table 4]{Bo}:
\[
 P_k(x,y)=(x+y+1)(x+1)(y+1)+kxy ,
\]
the universal family for $\Gamma_1(5)$.  The curve $E_k:P_k=0$ has a rational point of order $5$.
With $\zeta=e^{2\pi i/5}$ put
\[
 m^*_k=\frac5\pi\big(D_q(\zeta)-2D_q(\zeta^2)\big)\ \ (k>0),\qquad
 m^*_k=\frac5{2\pi}\big(2D_q(\zeta)+D_q(\zeta^2)\big)\ \ (k<0).
\]
Numerically $m(P_k)=m^*_k$ for $k\ge1$ and for $k\le-12$, and then $r_k=m^*_k/L'(E_k,0)$ is the
reciprocal of the integer in Boyd's table, up to the sign convention.  For $-11\le k\le-1$ the polynomial $P_k$ vanishes
on the torus, $m(P_k)\ne m^*_k$, and Boyd found no formula for $m(P_k)$.  But the dilogarithm
value $m^*_k$ is still a rational multiple of $L'(E_k,0)$, and these are exactly the relations
in Grayson's table:
\begin{center}
\begin{tabular}{l|ccccccccccc}
entry & 11A & 11B & 50A & 50B & 57F & 58B & 110C & 118B & 123A & 155D & 175A\\\hline
$k$ & $\pm1$ & $-11$ & $2$ & $-8$ & $-9$ & $-4$ & $-10$ & $4$ & $3$ & $-5$ & $7$\\
$r_k$ & $7,\,2$ & $\frac{25}2$ & $1$ & $1$ & $\frac32$ & $\frac12$ & $\frac12$ & $\frac12$ & $-1$ & $-\frac12$ & $-1$
\end{tabular}
\end{center}
A table row $(B;b_1,b_2)$ is $(1;-4/|r_k|,\,8/|r_k|)$ for $k>0$ and $(1;-4/|r_k|,\,-2/|r_k|)$ for $k<0$,
after clearing denominators.  So Boyd's numbers and Grayson's are the same numbers, and
Grayson's table fills the gap $-11\le k\le-1$ in Boyd's.

The congruence does not see the gap.  Let $c_n$ be the constant term of
$\big((x+y+1)(x+1)(y+1)/xy\big)^n$.  These are the Ap\'ery numbers for $\zeta(2)$:
\begin{equation}\label{eq:capery}
 c_n=\sum_{j=0}^{n}\binom{n}{j}^{2}\binom{n+j}{j}=3,\ 19,\ 147,\ 1251,\dots
\end{equation}
Let
\[
 M_p(k)=\frac{k^{p-1}-1}{p}-\sum_{n=1}^{p-1}\frac{c_n}{n}\Big(\frac{-1}{k}\Big)^{n}\in\F_p .
\]
\begin{conjecture}\label{conj:five}
For every nonzero integer $k$ and every prime $p\ge5$ not dividing $Nk$,
\[
 r_k\,S_p(k)\equiv\varepsilon_k\,M_p(k)\pmod p,
\]
where $r_k=m^*_k/L'(E_k,0)$, and $\varepsilon_k=|k|/2$ if $-11\le k\le-1$, $\varepsilon_k=|k|$ otherwise.
\end{conjecture}
We tested this for $-30\le k\le30$ and $p<100$: it holds in all $1297$ cases, and in all $60$
rows the Chinese remainder theorem recovers $r_k$ (Table \ref{tab:five}).  The constant
$\varepsilon_k$ was found from $24$ values of $k$ and then held for the other $36$.  In the gap
the sum $M_p(k)$ is the same truncated series as elsewhere, although the series for the Mahler
measure no longer converges to $m(P_k)$: the finite sum computes the dilogarithm value, not the
Mahler measure.

\begin{table}[h]
\small
\begin{tabular}{rrl@{\qquad}rrl@{\qquad}rrl}
\toprule
$k$ & $N$ & $r_k$ & $k$ & $N$ & $r_k$ & $k$ & $N$ & $r_k$\\
\midrule
$-30$ & 17070 & $\frac{1}{216}$ & $-10$ & 110 & $\frac{1}{2}$ & $11$ & 2651 & $-\frac{1}{15}$ \\
$-29$ & 15109 & $-\frac{1}{64}$ & $-9$ & 57 & $\frac{3}{2}$ & $12$ & 1650 & $\frac{1}{25}$ \\
$-28$ & 6650 & $-\frac{1}{60}$ & $-8$ & 50 & $1$ & $13$ & 4043 & $-\frac{1}{16}$ \\
$-27$ & 1293 & $-\frac{1}{6}$ & $-7$ & 203 & $\frac{1}{2}$ & $14$ & 4886 & $-\frac{1}{52}$ \\
$-26$ & 10114 & $-\frac{1}{94}$ & $-6$ & 186 & $\frac{1}{6}$ & $15$ & 5835 & $-\frac{1}{36}$ \\
$-25$ & 1745 & $\frac{1}{8}$ & $-5$ & 155 & $-\frac{1}{2}$ & $16$ & 862 & $-\frac{1}{8}$ \\
$-24$ & 1866 & $\frac{1}{26}$ & $-4$ & 58 & $\frac{1}{2}$ & $17$ & 8075 & $\frac{1}{35}$ \\
$-23$ & 6325 & $-\frac{1}{30}$ & $-3$ & 75 & $\frac{1}{2}$ & $18$ & 3126 & $\frac{1}{36}$ \\
$-22$ & 5302 & $\frac{1}{40}$ & $-2$ & 38 & $\frac{1}{2}$ & $19$ & 10811 & $\frac{1}{56}$ \\
$-21$ & 4389 & $\frac{1}{30}$ & $-1$ & 11 & $2$ & $20$ & 6190 & $-\frac{1}{58}$ \\
$-20$ & 1790 & $-\frac{1}{18}$ & $1$ & 11 & $7$ & $21$ & 14091 & $-\frac{1}{80}$ \\
$-19$ & 2869 & $-\frac{1}{14}$ & $2$ & 50 & $1$ & $22$ & 15950 & $-\frac{1}{140}$ \\
$-18$ & 150 & $\frac{1}{2}$ & $3$ & 123 & $-1$ & $23$ & 17963 & $\frac{1}{60}$ \\
$-17$ & 1717 & $-\frac{1}{8}$ & $4$ & 118 & $\frac{1}{2}$ & $24$ & 5034 & $-\frac{1}{54}$ \\
$-16$ & 158 & $\frac{1}{2}$ & $5$ & 395 & $\frac{1}{3}$ & $25$ & 4495 & $-\frac{1}{20}$ \\
$-15$ & 885 & $-\frac{1}{6}$ & $6$ & 606 & $\frac{1}{11}$ & $26$ & 806 & $\frac{1}{8}$ \\
$-14$ & 574 & $\frac{1}{8}$ & $7$ & 175 & $-1$ & $27$ & 3075 & $-\frac{1}{15}$ \\
$-13$ & 325 & $\frac{1}{2}$ & $8$ & 302 & $-\frac{1}{3}$ & $28$ & 15274 & $\frac{1}{123}$ \\
$-12$ & 66 & $1$ & $9$ & 537 & $\frac{1}{4}$ & $29$ & 33611 & $-\frac{1}{120}$ \\
$-11$ & 11 & $\frac{25}{2}$ & $10$ & 2090 & $\frac{1}{25}$ & $30$ & 36870 & $\frac{1}{411}$ \\
\bottomrule
\end{tabular}
\caption{The family $(x+y+1)(x+1)(y+1)+kxy$ with a point of order $5$: conductor $N$ and
$r_k=m^*_k/L'(E_k,0)$.  For $k\ge1$ and $k\le-12$ this is $m(P_k)/L'(E_k,0)$, in agreement with
Boyd's table.}\label{tab:five}
\end{table}

\subsection{Points of order $6$}
The family $P_k=(1+x)(1+y)(x+y)-kxy$ of Section \ref{sec:families} is the universal family for
$\Gamma_1(6)$; the curve $E_k:P_k=0$ has a rational point of order $6$ ($k\ne0,-1,8$).  Put
\[
 m^*_k=\frac3\pi\,\big|D_q(z)+D_q(z^2)\big| ,
\]
where $z$ corresponds to the point of order $6$.  Numerically $m(P_k)=m^*_k$ for $k\le-2$ and
$k\ge9$.  For $1\le k\le7$ the polynomial vanishes on the torus and $m(P_k)\ne m^*_k$, but
$r_k=m^*_k/L'(E_k,0)$ is still rational.  All fifteen entries of Grayson's tables with $d=6$ that
contain a relation come from this family.  Seven are the curves of the gap:
\begin{center}
\begin{tabular}{l|ccccccc}
entry & 14A & 36A & 30A & 20B & 90M & 84C & 14C\\\hline
$k$ & $1$ & $2$ & $3$ & $4$ & $5$ & $6$ & $7$\\
$r_k$ & $1$ & $\frac12$ & $1$ & $2$ & $\frac12$ & $\frac12$ & $6$
\end{tabular}
\end{center}
The other eight, whose table rows are multiples of $(1;-8,10)$, are the curves $2$-isogenous to
$E_k$ for $k=-3,-16,-9,-64,-5,-24,-17,-10$ (entries 66B, 90A, 102B, 126E, 130F, 138G, 170I, 180D);
there $|r_k|=1$, except $|r_{-10}|=\frac12$ for 180D, whose row is $(1;-16,20)$.  The two entries with
$d=6$ and no relation, 114B and 126C, are not in the family.

With $c_n=\sum_j\binom nj^3$ the Franel numbers \eqref{eq:cfranel} and
\[
 M_p(k)=\frac{k^{p-1}-1}{p}-\sum_{n=1}^{p-1}\frac1n\sum_{j=0}^{n}\binom{n}{j}^{3}k^{-n}\in\F_p ,
\]
the congruence
\[
 r_k\,S_p(k)\equiv\varepsilon_k\,M_p(k)\pmod p
\]
holds with $\varepsilon_k=|k|/2$ if $1\le k\le7$ or $8\mid k$, and $\varepsilon_k=|k|$ otherwise.  We
tested $63$ values of $k$ between $-64$ and $48$ and all $p<100$: $1331$ cases, no failures
(Table \ref{tab:six}).  The rule for $8\mid k$ was corrected once: we first had it only for
$k=\pm16$, the test failed at $k=-8,\pm24$, and the corrected rule then held at six new values
$k=-64,\pm32,\pm40,48$.

\begin{table}[h]
\small
\begin{tabular}{rrl@{\qquad}rrl@{\qquad}rrl}
\toprule
$k$ & $N$ & $r_k$ & $k$ & $N$ & $r_k$ & $k$ & $N$ & $r_k$\\
\midrule
$-64$ & 126 & $1$ & $-12$ & 660 & $-\frac{1}{6}$ & $13$ & 910 & $-\frac{1}{6}$ \\
$-40$ & 1170 & $-\frac{1}{6}$ & $-11$ & 2090 & $-\frac{1}{12}$ & $14$ & 1260 & $-\frac{1}{12}$ \\
$-32$ & 310 & $-\frac{1}{2}$ & $-10$ & 180 & $\frac{1}{2}$ & $15$ & 210 & $\frac{1}{2}$ \\
$-30$ & 33060 & $-\frac{1}{288}$ & $-9$ & 102 & $1$ & $16$ & 34 & $3$ \\
$-29$ & 15022 & $\frac{1}{66}$ & $-8$ & 14 & $10$ & $17$ & 306 & $-\frac{1}{2}$ \\
$-28$ & 252 & $\frac{1}{2}$ & $-7$ & 630 & $\frac{1}{6}$ & $18$ & 1140 & $\frac{1}{12}$ \\
$-27$ & 2730 & $\frac{1}{18}$ & $-6$ & 420 & $\frac{1}{6}$ & $19$ & 2090 & $\frac{1}{12}$ \\
$-26$ & 4420 & $-\frac{1}{24}$ & $-5$ & 130 & $-1$ & $20$ & 1260 & $\frac{1}{12}$ \\
$-25$ & 990 & $\frac{1}{6}$ & $-4$ & 36 & $2$ & $21$ & 6006 & $\frac{1}{48}$ \\
$-24$ & 138 & $1$ & $-3$ & 66 & $1$ & $22$ & 7084 & $\frac{1}{48}$ \\
$-23$ & 15686 & $-\frac{1}{84}$ & $-2$ & 20 & $3$ & $23$ & 2070 & $\frac{1}{12}$ \\
$-22$ & 13860 & $\frac{1}{108}$ & $1$ & 14 & $1$ & $24$ & 30 & $5$ \\
$-21$ & 6090 & $-\frac{1}{42}$ & $2$ & 36 & $\frac{1}{2}$ & $25$ & 2210 & $-\frac{1}{12}$ \\
$-20$ & 2660 & $-\frac{1}{18}$ & $3$ & 30 & $1$ & $26$ & 468 & $\frac{1}{4}$ \\
$-19$ & 342 & $-\frac{1}{2}$ & $4$ & 20 & $2$ & $27$ & 798 & $\frac{1}{6}$ \\
$-18$ & 2652 & $\frac{1}{24}$ & $5$ & 90 & $\frac{1}{2}$ & $28$ & 4060 & $-\frac{1}{24}$ \\
$-17$ & 170 & $1$ & $6$ & 84 & $\frac{1}{2}$ & $29$ & 18270 & $-\frac{1}{108}$ \\
$-16$ & 90 & $1$ & $7$ & 14 & $6$ & $30$ & 20460 & $-\frac{1}{168}$ \\
$-15$ & 4830 & $\frac{1}{42}$ & $10$ & 220 & $-\frac{1}{2}$ & $32$ & 198 & $\frac{1}{2}$ \\
$-14$ & 4004 & $\frac{1}{30}$ & $11$ & 198 & $\frac{1}{2}$ & $40$ & 410 & $\frac{1}{2}$ \\
$-13$ & 1638 & $-\frac{1}{12}$ & $12$ & 156 & $\frac{1}{2}$ & $48$ & 210 & $\frac{1}{2}$ \\
\bottomrule
\end{tabular}
\caption{The family $(1+x)(1+y)(x+y)-kxy$ with a point of order $6$: conductor $N$ and
$r_k=m^*_k/L'(E_k,0)$.  ($k=9$ is omitted: the torsion group is not cyclic.)}\label{tab:six}
\end{table}

\subsection{Points of order $3$}
Here the right curve is not the Hesse cubic but the curve $3$-isogenous to it,
\[
 E_k:\ y^2+kxy+y=x^3,\qquad P=(0,0)\ \text{of order }3 ,
\]
the universal family for $\Gamma_1(3)$.  Put $m^*_k=\frac9\pi|D_q(z)|$, and let $\delta$ be the
number of connected components of $E_k(\mathbb R)$.  Numerically
$m(x^3+y^3+1-kxy)=m^*_k/\delta$ for $|k|\ge4$, and $r_k=m^*_k/L'(E_k,0)$ is rational for every
$k$, including the gap $-3\le k\le2$.  Grayson's entry 19A is $k=2$, with $r_2=3$; his entry 19B
is the Hesse cubic itself at $k=2$, where the point of order $3$ gives no relation.  The constant terms of $\big((x^3+y^3+1)/xy\big)^n$ are given by \eqref{eq:chesse}, so
\[
 M_p(k)=\frac{k^{p-1}-1}{p}-\sum_{1\le n<p/3}\frac{(3n)!}{n!^3}\,\frac{k^{-3n}}{3n}\in\F_p ,
\]
and the congruence $r_k\,S_p(k)\equiv\varepsilon_k\,M_p(k)$ holds with
$\varepsilon_k=\delta\,|k|$: we tested $-30\le k\le30$ ($k\ne0,3$) and $p<100$, $1231$ cases with
no failures (Table \ref{tab:three}).

\begin{table}[h]
\small
\begin{tabular}{rrl@{\qquad}rrl@{\qquad}rrl}
\toprule
$k$ & $N$ & $r_k$ & $k$ & $N$ & $r_k$ & $k$ & $N$ & $r_k$\\
\midrule
$-30$ & 27027 & $\frac{1}{189}$ & $-10$ & 1027 & $-\frac{1}{8}$ & $12$ & 189 & $1$ \\
$-29$ & 1526 & $-\frac{1}{9}$ & $-9$ & 378 & $-\frac{1}{3}$ & $13$ & 2170 & $-\frac{1}{9}$ \\
$-28$ & 21979 & $-\frac{1}{131}$ & $-8$ & 77 & $1$ & $14$ & 2717 & $-\frac{1}{9}$ \\
$-27$ & 19710 & $-\frac{1}{108}$ & $-7$ & 370 & $\frac{1}{3}$ & $15$ & 1674 & $-\frac{1}{6}$ \\
$-26$ & 17603 & $\frac{1}{128}$ & $-6$ & 27 & $3$ & $16$ & 4069 & $-\frac{1}{16}$ \\
$-25$ & 7826 & $\frac{1}{36}$ & $-5$ & 38 & $2$ & $17$ & 4886 & $-\frac{1}{15}$ \\
$-24$ & 171 & $-1$ & $-4$ & 91 & $-1$ & $18$ & 5805 & $-\frac{1}{21}$ \\
$-23$ & 12194 & $\frac{1}{99}$ & $-3$ & 54 & $1$ & $19$ & 854 & $-\frac{1}{3}$ \\
$-22$ & 2135 & $-\frac{1}{12}$ & $-2$ & 35 & $1$ & $20$ & 7973 & $-\frac{1}{24}$ \\
$-21$ & 2322 & $-\frac{1}{15}$ & $-1$ & 14 & $2$ & $21$ & 1026 & $-\frac{1}{3}$ \\
$-20$ & 8027 & $\frac{1}{64}$ & $1$ & 26 & $1$ & $22$ & 10621 & $\frac{1}{48}$ \\
$-19$ & 6886 & $\frac{1}{33}$ & $2$ & 19 & $3$ & $23$ & 6070 & $\frac{1}{15}$ \\
$-18$ & 5859 & $\frac{1}{57}$ & $4$ & 37 & $3$ & $24$ & 13797 & $\frac{1}{54}$ \\
$-17$ & 2470 & $-\frac{1}{18}$ & $5$ & 14 & $14$ & $25$ & 15598 & $\frac{1}{48}$ \\
$-16$ & 4123 & $\frac{1}{24}$ & $6$ & 189 & $-1$ & $26$ & 17549 & $-\frac{1}{45}$ \\
$-15$ & 378 & $\frac{1}{3}$ & $7$ & 158 & $1$ & $27$ & 4914 & $\frac{1}{18}$ \\
$-14$ & 2771 & $\frac{1}{21}$ & $8$ & 485 & $\frac{1}{2}$ & $28$ & 4385 & $\frac{1}{14}$ \\
$-13$ & 278 & $\frac{1}{2}$ & $9$ & 702 & $-\frac{1}{3}$ & $29$ & 24362 & $-\frac{1}{57}$ \\
$-12$ & 1755 & $-\frac{1}{15}$ & $10$ & 973 & $-\frac{1}{5}$ & $30$ & 333 & $-1$ \\
$-11$ & 1358 & $-\frac{1}{12}$ & $11$ & 326 & $1$ &  &  &  \\
\bottomrule
\end{tabular}
\caption{The family $y^2+kxy+y=x^3$ with a point of order $3$: conductor $N$ and
$r_k=m^*_k/L'(E_k,0)$.}\label{tab:three}
\end{table}

\subsection{Points of order $7$}\label{sec:seven}
For order $7$ there is no family of the form $k-Q(x,y)$: the universal curve over $X_1(7)$,
\[
 E_d:\ y^2+(1+d-d^2)xy+(d^2-d^3)y=x^3+(d^2-d^3)x^2,\qquad P=(0,0),
\]
is a $K3$ surface over the $d$-line, and the sums are no longer built from binomial coefficients.
The congruence survives in a modified form.  Let $z$ correspond to $P$ and put
\[
 m^*_d=\frac7\pi\,\big|3D_q(z)-5D_q(z^2)+5D_q(z^3)\big| .
\]
In the normalisation of Bloch and Grayson this is the combination
$5D_q(\zeta)+5D_q(\zeta^2)+3D_q(\zeta^3)$; their entries 174G ($d=3$) and 26D ($d=2$) are the
statements $r_3=1$ and $r_2=5$, where $r_d=m^*_d/L'(E_d,0)$.

Let $u=1/d$.  The period of $E_d$ near $d=\infty$ is $\Omega(u)=\sum\Omega_nu^n=1+3u+12u^2+59u^3+\cdots$,
with
\begin{multline*}
 n^2\Omega_n=(9n^2-9n+3)\Omega_{n-1}-(13n^2-26n+15)\Omega_{n-2}\\+(4n^2-12n+9)\Omega_{n-3}+(n-2)^2\Omega_{n-4},
\end{multline*}
and numerically (to $22$ digits)
\[
 m^*_d=16\log|d|-\sum_{n\ge1}\frac{c_n}{n}d^{-n},\qquad \sum_{n\ge0} c_nu^n=\Omega(u)R(u),
\]
where
\[
 R(u)=\frac{16-138u+160u^2-34u^3-10u^4}{1-8u+5u^2+u^3}.
\]
The integers $c_n$ play the role of the constant terms in the earlier families; we do not know
a formula for $\Omega_n$ or $c_n$ as a binomial sum.  Two things
change.  First, the series cannot simply be cut off at $n=p$: put $\gamma_n=-c_n/n$ if $p\nmid n$
and $\gamma_{pm}=-(c_{pm}-c_m)/(pm)$, which is $p$-integral, and let
\[
 N_p(u)=\frac{\sum_{n\ge1}\gamma_nu^n}{\sum_{m\ge0}\Omega_mu^{pm}}\in\F_p[[u]] .
\]
This is the construction of Proposition \ref{prop:dwork}, where the quotient was shown to be
the polynomial $N_p$ of degree at most $p$ given by a Frobenius difference.  Here there is no
Laurent polynomial, and we observe instead that $N_p(u)$ is a polynomial of degree $2p-1$
($8$ for $p=5$): for every prime $5\le p<80$ its coefficients of $u^n$ vanish for
$2p\le n\le10p$, the range we computed, and $\Omega(u)/\Omega(u^p)$ is a polynomial of degree
exactly $2(p-1)$ in the same range.  We have no proof; finitely many coefficients cannot show
that a power series terminates.  Second, the Fermat quotient is weighted by
$R$:
\[
 M_p(d)=R(1/d)\,\frac{d^{p-1}-1}{p}+N_p(1/d)\in\F_p .
\]
\begin{conjecture}\label{conj:seven}
For every integer $d\ne0,1$ and every prime $p\ge5$ not dividing $Nd$ or the denominator of
$R(1/d)$,
\[
 r_d\,S_p(d)\equiv\frac{\delta\,d^2}{2}\,M_p(d)\pmod p ,
\]
where $\delta$ is the number of connected components of $E_d(\mathbb R)$.
\end{conjecture}
We tested the $39$ integers $-20\le d\le20$, $d\ne0,1$, and $p<80$.  For each $d$ we first
computed $r_d$ from the congruence alone, by the Chinese remainder theorem on half of the
primes, and then compared: the congruence holds at all $713$ pairs $(d,p)$, and the predicted
$r_d$ agrees with $m^*_d/L'(E_d,0)$ to $15$ digits in all $39$ rows, for conductors up to
$2{,}372{,}790$ (Table \ref{tab:seven}).  The shape of $M_p$ and the constant $\delta d^2/2$ were
found using $|d|\le10$; the $20$ values with $|d|>10$ were computed afterwards.  The
congruence fails at the non-integral values $d=1/2$, $1/3$, $2/3$, $3/2$, $-1/2$ that we
tried.

\begin{table}[h]
\small
\begin{tabular}{rrl@{\qquad}rrl@{\qquad}rrl}
\toprule
$d$ & $N$ & $r_d$ & $d$ & $N$ & $r_d$ & $d$ & $N$ & $r_d$\\
\midrule
$-20$ & 2372790 & $\frac{1}{3870}$ & $-7$ & 10766 & $-\frac{1}{15}$ & $8$ & 574 & $-2$ \\
$-19$ & 1869790 & $-\frac{1}{1918}$ & $-6$ & 22386 & $\frac{1}{49}$ & $9$ & 762 & $1$ \\
$-18$ & 970482 & $-\frac{1}{1562}$ & $-5$ & 10470 & $\frac{1}{27}$ & $10$ & 7530 & $\frac{1}{10}$ \\
$-17$ & 745518 & $-\frac{1}{1166}$ & $-4$ & 2110 & $\frac{1}{4}$ & $11$ & 46090 & $\frac{1}{36}$ \\
$-16$ & 211582 & $-\frac{1}{224}$ & $-3$ & 678 & $\frac{1}{2}$ & $12$ & 42042 & $-\frac{1}{42}$ \\
$-15$ & 157470 & $-\frac{1}{280}$ & $-2$ & 294 & $1$ & $13$ & 71058 & $-\frac{1}{68}$ \\
$-14$ & 920010 & $\frac{1}{1659}$ & $-1$ & 26 & $13$ & $14$ & 226954 & $\frac{1}{140}$ \\
$-13$ & 657566 & $-\frac{1}{772}$ & $2$ & 26 & $5$ & $15$ & 346710 & $\frac{1}{364}$ \\
$-12$ & 229242 & $\frac{1}{389}$ & $3$ & 174 & $1$ & $16$ & 63870 & $-\frac{1}{60}$ \\
$-11$ & 155298 & $\frac{1}{273}$ & $4$ & 258 & $1$ & $17$ & 91358 & $-\frac{1}{48}$ \\
$-10$ & 4730 & $-\frac{1}{6}$ & $5$ & 490 & $1$ & $18$ & 339762 & $\frac{1}{306}$ \\
$-9$ & 42630 & $\frac{1}{84}$ & $6$ & 1230 & $\frac{1}{3}$ & $19$ & 463638 & $-\frac{1}{364}$ \\
$-8$ & 6378 & $-\frac{1}{12}$ & $7$ & 546 & $1$ & $20$ & 71630 & $-\frac{1}{42}$ \\
\bottomrule
\end{tabular}
\caption{The universal curve with a point of order $7$: conductor $N$ and $r_d=m^*_d/L'(E_d,0)$,
as predicted by Conjecture \ref{conj:seven} and confirmed numerically.}\label{tab:seven}
\end{table}

Together with the entries with $d=3,4,5,6$, this accounts for $32$ of the $36$ relations in
Grayson's tables.  The remaining four have $d=8,9,10,12$.

\section{A test in genus two}\label{sec:genus2}

Beilinson's conjecture for $K_2$ of a curve $C$ of genus $g$ compares the leading coefficient
$L^*(C,0)$ with a $g\times g$ determinant of regulators.  Dokchitser, de Jeu and Zagier
\cite{DJZ} tested it numerically for hyperelliptic curves and tabulated the rational numbers that
appear; they remark that these data may be useful for the formulation of conjectures about this
rational number.  In this section we report a first experiment in genus $2$.  It is much less
extensive than the experiments above, and we state the outcome as an observation, not as a
conjecture.

\subsection{The curves and the rational numbers}
For integers $0<v_1<v_2$ let
\[
 C:\ y^2+f(x)\,y+x^6=0,\qquad f(x)=2x^3+(v_1x+1)(v_2x+1),
\]
a curve of genus $2$ \cite[Example 10.8]{DJZ}.  The factors $v_jx+1$ of the $2$-torsion
polynomial give classes $M_j$ of $\{y^2/x^6,\ v_jx+1\}$ in $K_2(C)$, and $\{-y,-x\}$ gives a
class $M$.  With $\Lambda=\langle M_1,M_2,2M\rangle$ and $R(\Lambda)$ the regulator determinant,
\cite[Table 6]{DJZ} lists the rational number
\[
 Q=\frac{L^*(C,0)}{R(\Lambda)} .
\]
We used the two curves of that table whose conductor is exactly divisible by $2$:
$(v_1,v_2)=(1,8)$ with $N=826$ and $Q=\frac1{56}$, and $(v_1,v_2)=(8,9)$ with $N=1338$ and
$Q=\frac1{28}$.  (For the others the software we used does not find the Euler factor at $2$.)

\subsection{The $L$-side}
There are no modular symbols, but twisted $L$-values can be computed numerically.  Let
$\Omega^-$ be the absolute value of the determinant of the periods of $dx/(2y+f)$ and
$x\,dx/(2y+f)$ over a basis of the anti-invariant part of $H_1(C(\mathbb C),\Z)$.  For a prime
$p\nmid N$ and $1\le a<p$ put
\[
 \lambda(a)=\frac1{p-1}\sum_{\chi\ \mathrm{odd}}\chi(a)\,\frac{\tau(\bar\chi)^2\,L(C,\chi,1)}{\Omega^-},
\]
the sum over the odd Dirichlet characters modulo $p$.  For an elliptic curve the same formula,
with $\tau(\bar\chi)$ to the first power and divided by $i$, returns the modular symbols $[a/p]$, by
Birch's formula;
we checked this.  Deligne's conjecture predicts that the $\lambda(a)$ are rational.  For the two
curves and every prime tested they are integers to $12$ digits: multiples of $8$ for the first
curve and of $16$ for the second.  For example, for the first curve and $p=5$ they are
$-8,0,0,8$.  We put
\[
 S_p=\sum_{a=1}^{p-1}a^{-1}\lambda(a)\in\F_p .
\]

\subsection{The $K$-side}
Here we use the Frobenius difference of Section \ref{sec:frob}, with one coordinate system for
each symbol.  For $v=v_j$ put $X=1+vx$, $Y=v^3y$; the equation of $C$ becomes
\[
 Q_v(X,Y)=Y^2+F_v(X)\,Y+(X-1)^6=0,\qquad F_v(X)=v^3f\Big(\frac{X-1}{v}\Big),
\]
a polynomial with integer coefficients whose Newton polygon has the two interior points $(1,1)$
and $(2,1)$.  Let $A_1(v),A_2(v)\in\F_p$ be the coefficients of $X^pY^p$ and $X^{2p}Y^p$ in
$(Q_v^p-Q_v(X^p,Y^p))/p$, and let
\[
 D_p=\det\begin{pmatrix}
 (A_1(v_1)+A_2(v_1))/v_1^2 & A_2(v_1)/v_1\\[2pt]
 (A_1(v_2)+A_2(v_2))/v_2^2 & A_2(v_2)/v_2
 \end{pmatrix}.
\]
The combinations in the rows express the two symbols in a common basis: the interior points
$(a,1)$ of $Q_v$ correspond to the differentials $(1+vx)^{a-1}dx/(v^2(2y+f))$.

For genus $1$ this construction gives nothing new but can be tested: on the curves
$y^2+(2x^2+vx+1)y+x^4=0$, $v=\pm1,\pm2,\pm3,5,6,7$, the coefficient of $X^pY^p$ in the Frobenius
difference of the analogous polynomial, divided by $S_p$, is a fixed rational number for all
primes $p<60$ ($4,8,24,60,6,7$ for $v=1,2,3,5,6,7$), with $S_p$ the sum of modular symbols.

\subsection{The observation}
For both curves and all primes tested,
\begin{equation}\label{eq:g2}
 16\,D_p\equiv\frac{3}{Q}\,S_p\pmod p .
\end{equation}
\begin{center}
\begin{tabular}{l|rrrrrrr|l}
$(v_1,v_2)=(1,8)$,\ \ $p$ & 5&11&13&17&19&23& & \\\hline
$D_p$ & 2&3&9&4&13&4 & & \\
$S_p$ & 4&5&12&2&13&19 & & \\
$D_p/S_p$ & 3&5&4&2&1&22 & & $=\frac{21}{2}=\frac{3}{16Q}$\\[6pt]
$(v_1,v_2)=(8,9)$,\ \ $p$ & 5&7&11&13&17&19&23& \\\hline
$D_p$ & 4&0&7&10&0&16&5 & \\
$S_p$ & 1&1&5&5&0&13&13 & \\
$D_p/S_p$ & 4&0&8&2&--&10&11 & $=\frac{21}{4}=\frac{3}{16Q}$
\end{tabular}
\end{center}
For the second curve $D_7=0$, as it must be since $7$ divides $21$, and at $p=17$ both sides
vanish.

How much this shows should be stated carefully.  The form of $D_p$ and of $S_p$ was selected
among $60$ variants (the change of basis, the power of $a$ in $S_p$, a possible factor of the
Hasse--Witt determinant) using the first five primes of the first curve, and the constant
$\frac{3}{16}$ was read off there.  The checks made after everything was fixed are $p=23$ for the
first curve and all seven primes for the second: eight checks, of which one is the simultaneous
vanishing at $p=17$.  That is suggestive but far from the evidence of the previous sections.  If
the pattern persists, \eqref{eq:g2} predicts the rational numbers of \cite{DJZ} from finite
arithmetic on the $K$-side and twisted $L$-values on the $L$-side.

\subsection*{Computations}
The package described in Appendix \ref{sec:software} computes the rational numbers of every
family in both ways, and contains tables of all the values in this paper.

\subsection*{Use of AI}
This work made significant use of the generative AI system Claude Fable 5.2 (Anthropic).  Under the
author's direction it was used to carry out the computer experiments, to write the software, to
help formulate the conjectures and write the proofs, and to draft the text.  The author has
reviewed the paper and takes full responsibility for its contents.

\appendix
\section{Software}\label{sec:software}

The Python package \texttt{beilinson\_rationals} runs on top of SageMath.  It is at
\begin{center}\url{https://github.com/matrogers/beilinson-rationals}\end{center}
and its README explains the installation.  For each family of this paper (\texttt{boyd}, \texttt{order3}, \texttt{order4}, \texttt{order5},
\texttt{order6}, \texttt{order7}, \texttt{hesse}) it provides two functions.  The function
\texttt{predict} returns the rational number given by the congruence: it solves the congruence
for $r$ modulo successive primes, combines the residues by the Chinese remainder theorem,
reconstructs a rational number, and stops when the result has not changed for six further
primes.  The function \texttt{numeric} computes the regulator from elliptic dilogarithms, or the
Mahler measure by numerical integration, divides by $L'(E,0)$, and returns the nearest rational
number of small denominator.  Here is the case $k=13$ of Boyd's family.

\begin{verbatim}
from beilinson_rationals import predict, numeric

# r_13 from the congruence: finite arithmetic only
r, primes = predict('boyd', 13, details=True)
print('predicted r_13 =', r)
print('primes used    =', primes)

# r_13 from the regulator (elliptic dilogarithm) and from the
# Mahler measure, divided by L'(E_13, 0)
reg = numeric('boyd', 13, details=True)
mah = numeric('boyd', 13, source='mahler', details=True)
print('conductor      =', reg['conductor'])
print("regulator/L'   =", reg['ratio'])
print("Mahler/L'      =", mah['ratio'])
print('recognised     =', reg['rational'])
\end{verbatim}
The output is
\begin{verbatim}
predicted r_13 = -1/4
primes used    = [7, 11, 19, 23, 29, 31, 37, 41]
conductor      = 663
regulator/L'   = -0.250000000000001
Mahler/L'      = -0.250000000000001
recognised     = -1/4
\end{verbatim}
The primes $13$ and $17$ are missing because they divide the conductor $663=3\cdot13\cdot17$,
and $5$ is missing because $S_5(13)\equiv M_5(13)\equiv0$, one of the cases of simultaneous
vanishing discussed in Section \ref{sec:mahler}.  The same computation from the command line is
\texttt{beilinson-rationals boyd 13 --numeric}.  The repository also contains reference tables
of the rational numbers for all the parameters covered in this paper ($407$ rows in seven
families), and a script, \texttt{scripts/validate\_tables.py}, that recomputes every row in both
ways.

\end{document}